\documentclass[11pt,letterpaper]{amsart}
\usepackage[T1]{fontenc}
\usepackage[utf8]{inputenc}
\usepackage{lmodern}
\usepackage[margin=1in]{geometry}
\usepackage{amssymb,mathtools}
\usepackage{enumitem}
\usepackage{microtype}
\usepackage{float}
\usepackage{tikz}
\usetikzlibrary{arrows.meta}
\usepackage[colorlinks,linkcolor=blue!70!black,citecolor=blue!70!black,urlcolor=blue!70!black]{hyperref}

\setlist[enumerate]{label=\textup{(\alph*)},leftmargin=2.2em,itemsep=2pt,topsep=3pt}

\newtheorem{theorem}{Theorem}[section]
\newtheorem{lemma}[theorem]{Lemma}
\newtheorem{corollary}[theorem]{Corollary}
\newtheorem{proposition}[theorem]{Proposition}
\theoremstyle{definition}
\newtheorem{definition}[theorem]{Definition}
\newtheorem{question}[theorem]{Question}
\newtheorem{remark}[theorem]{Remark}

\newcommand{\Z}{\mathbb{Z}}
\newcommand{\reg}{\operatorname{reg}}
\newcommand{\pr}{\operatorname{par}}
\newcommand{\Fo}{F^{\mathrm{odd}}}
\newcommand{\Fe}{F^{\mathrm{even}}}

\title[A parity identity for tournaments]{A parity identity for tournaments and the inducibility of carousels}
\author{Witold Sikora}
\address{Faculty of Mathematics and Computer Science, Jagiellonian University, \L ojasiewicza 6, 30-348 Krak\'ow, Poland}
\email{witold.sikora@student.uj.edu.pl}
\author{Piotr Kuc}
\address{Faculty of Mathematics and Computer Science, Jagiellonian University, \L ojasiewicza 6, 30-348 Krak\'ow, Poland}
\email{piotr.kuc@student.uj.edu.pl}
\date{December 2026}

\begin{document}

\begin{abstract}
Call a set of vertices of a tournament \emph{parity-regular} if all in-degrees of the subtournament that it induces have the same parity. We prove an exact identity for the generating function of the parity-regular sets. Because tournaments are antisymmetric, the identity yields upper bounds that do not depend on the tournament. For example, every tournament on $n$ vertices has at most $2\varphi^n-1$ parity-regular sets, where $\varphi$ is the golden ratio, and the base $\varphi$ is optimal. We then use the identity to count regular subtournaments. For odd $n$, every tournament on $n$ vertices has at most $L_n$ parity-regular sets of odd size, and hence at most $L_n$ regular subtournaments, where $L_n$ is the $n$-th Lucas number. Equality holds only for the carousel $R_n$, the tournament on $\mathbb{Z}_n$ in which each $x$ beats $x+1,\dots,x+\frac{n-1}2$. Moreover, for all $n$ and $k\ge1$, every tournament on $n$ vertices has at most $\bigl(\frac{en}{4k+2}\bigr)^{2k+1}$ regular subtournaments on $2k+1$ vertices. Consequently, the inducibility of $R_{2k+1}$ lies between $4^{-k}$, the value conjectured by Coregliano, and $(1+o(1))\sqrt{\pi k}\,4^{-k}$.
\end{abstract}

\maketitle

\section{Introduction}

Throughout, $T$ is a tournament on a finite vertex set $V := V(T)$, and $n=|V|$. We write $u\to w$ for an arc from $u$ to $w$, and we say that $u$ \emph{beats} $w$. For $X\subseteq V$, let $T[X]$ denote the subtournament induced on $X$. A tournament is \emph{regular} if all its in-degrees are equal. In a regular tournament on $m$ vertices every in-degree is $(m-1)/2$, so $m$ is odd. We call a non-empty set $X\subseteq V$ \emph{regular} if $T[X]$ is a regular tournament. For $m\ge 1$, let $\reg_m(T)$ denote the number of regular sets of size $m$ in $T$.

Our approach is to relax this condition and to look only at the parities of the in-degrees.

\begin{definition}\label{def:parity}
A set $X\subseteq V$ is \emph{parity-regular} if all in-degrees of $T[X]$ have the same parity. For $m\ge0$, let $\pr_m(T)$ denote the number of parity-regular sets of size $m$ in $T$; thus $\pr_0(T)=1$, counting the empty set.
\end{definition}

Every regular set has odd size and is parity-regular, so $\reg_m(T)\le\pr_m(T)$ for every odd $m$. The converse fails. For example, a cyclic triangle together with a vertex that beats all other vertices and a vertex that is beaten by all other vertices has the in-degrees $2,2,2,0,4$. These five vertices form a parity-regular set that is not regular. The advantage of the larger family is that its generating function satisfies an exact identity (Theorem~\ref{thm:identity}). All our upper bounds for regular sets are special cases of bounds for parity-regular sets of odd size.

\subsection{Regular subtournaments}
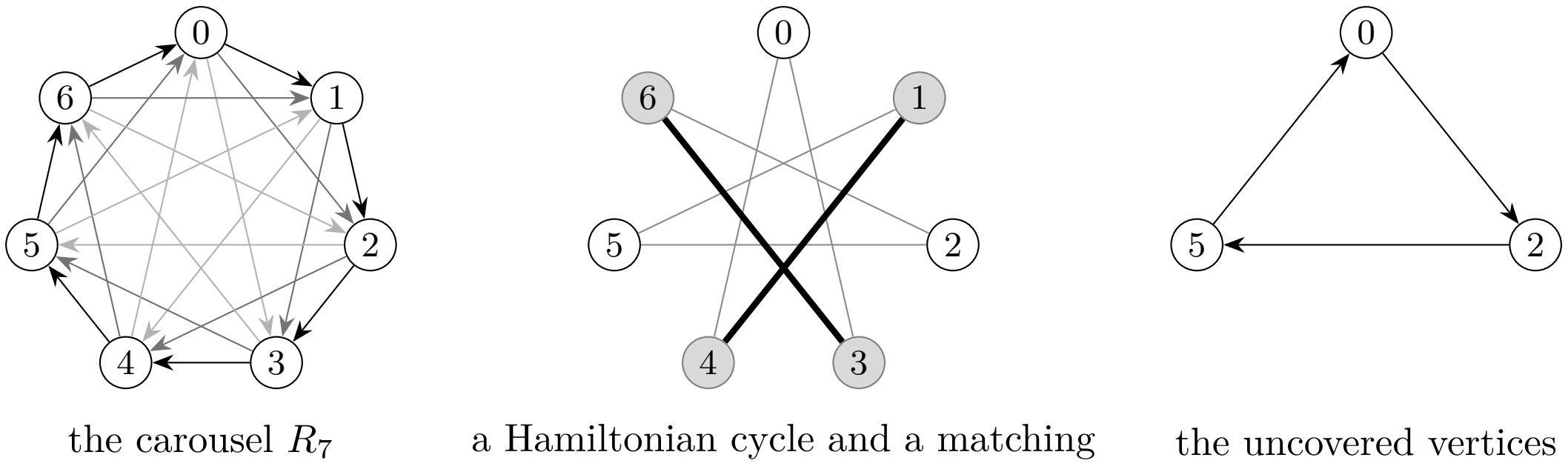
\begin{figure}[H]
\centering
\begin{tikzpicture}[>={Stealth[length=1.9mm]},v/.style={circle,draw,inner sep=1.3pt,minimum size=4.6mm,font=\footnotesize,fill=white}]
\begin{scope}
\foreach \i in {0,...,6}{\node[v] (a\i) at ({90-360/7*\i}:1.55) {\i};}
\foreach \i in {0,...,6}{
 \pgfmathtruncatemacro\j{mod(\i+1,7)}\pgfmathtruncatemacro\l{mod(\i+2,7)}\pgfmathtruncatemacro\q{mod(\i+3,7)}
 \draw[->,black!30] (a\i)--(a\q);\draw[->,black!55] (a\i)--(a\l);\draw[->,black] (a\i)--(a\j);}
\node at (0,-2.1) {\small the carousel $R_7$};
\end{scope}
\begin{scope}[xshift=5.2cm]
\foreach \i in {1,3,4,6}{\node[v,fill=black!15,draw=black!50] (b\i) at ({90-360/7*\i}:1.55) {\i};}
\foreach \i in {0,2,5}{\node[v] (b\i) at ({90-360/7*\i}:1.55) {\i};}
\foreach \i/\j in {0/3,3/6,6/2,2/5,5/1,1/4,4/0}{\draw[black!45] (b\i)--(b\j);}
\draw[line width=1.6pt] (b3)--(b6); \draw[line width=1.6pt] (b1)--(b4);
\node at (0,-2.1) {\small a Hamiltonian cycle and a matching};
\end{scope}
\begin{scope}[xshift=10.4cm]
\foreach \i in {0,2,5}{\node[v] (c\i) at ({90-360/7*\i}:1.55) {\i};}
\draw[->] (c0)--(c2);\draw[->] (c2)--(c5);\draw[->] (c5)--(c0);
\node at (0,-2.1) {\small the uncovered vertices};
\end{scope}
\end{tikzpicture}
\caption{Left: the carousel $R_7$, in which each vertex beats the next three vertices clockwise. Middle: the Hamiltonian cycle with edges $\{a,a+3\}$, and its matching formed by $\{3,6\}$ and $\{1,4\}$. Right: the uncovered vertices $0,2,5$ induce the carousel $R_3$.}
\label{fig:matching}
\end{figure}

How many regular sets can a tournament have? The extremal examples are the carousels. For $k\ge 0$, the \emph{carousel} $R_{2k+1}$ is the tournament on $\Z_{2k+1}$ in which $x\to x+j$ for $j=1,\dots,k$ (Figure~\ref{fig:matching}). It is regular, since every vertex has in-degree $k$. Let $L_n$ denote the $n$-th Lucas number, defined by $L_1=1$, $L_2=3$ and $L_n=L_{n-1}+L_{n-2}$ for $n\ge3$.

\begin{theorem}\label{thm:lucas}
Let $n$ be odd. Every tournament on $n$ vertices has at most $L_n$ regular sets, and up to isomorphism the carousel $R_n$ is the only one with exactly $L_n$ regular sets. Moreover, every tournament $T$ on $n$ vertices satisfies
\[
\sum_{m\ge1}\reg_m(T)\,t^m\ \le\ \sum_{m\ge1}\reg_m(R_n)\,t^m\qquad\text{for all real } t\ge0.
\]
More generally, every tournament $T$ on $n$ vertices has at most $L_n$ parity-regular sets of odd size, again with equality only for $R_n$, and it satisfies
\[
\sum_{m\ \mathrm{odd}}\pr_m(T)\,t^m\ \le\ \sum_{m\ge1}\reg_m(R_n)\,t^m\qquad\text{for all real } t\ge0.
\]
\end{theorem}

The carousels attain the bound because their regular sets have a simple description. For $k\ge1$, the regular sets of $R_{2k+1}$ are exactly the sets of vertices left uncovered by the matchings of the Hamiltonian cycle with edges $\{a,a+k\}$ modulo $2k+1$ (Figure~\ref{fig:matching}). An $n$-cycle has exactly $L_n$ matchings, the empty one included.

Let $\varphi=(1+\sqrt5)/2$ denote the golden ratio. Then $L_n=(1+o(1))\varphi^n$, so the maximum in Theorem~\ref{thm:lucas} grows exponentially. In contrast, the expected number of regular sets in a uniformly random tournament on $n$ vertices is subexponential, namely $e^{\Theta(n^{2/3})}$ (Section~\ref{sec:regular}).

Theorem~\ref{thm:lucas} counts regular sets of all sizes together. For a single size we prove the following bound.

\begin{theorem}\label{thm:fixed}
Let $k\ge1$. Every tournament on $n$ vertices has at most $\bigl(\frac{en}{4k+2}\bigr)^{2k+1}$ regular sets of size $2k+1$. More generally, it has at most this many parity-regular sets of size $2k+1$.
\end{theorem}

For fixed $k$ and large $n$, this is optimal up to a factor $O(\sqrt k)$, because $\reg_{2k+1}(R_n)=(4^{-k}+o(1))\binom n{2k+1}$ as $n\to\infty$ through the odd integers (Section~\ref{sec:regular}).

\subsection{Inducibility of carousels}
Let $H$ be a tournament on $\ell$ vertices. For a tournament $T$ on $n\ge\ell$ vertices, let $p(H;T)$ be the proportion of $\ell$-subsets of $V(T)$ that induce a copy of $H$. The \emph{inducibility} of $H$ is
\[
I(H)=\lim_{n\to\infty}\ \max_{|V(T)|=n}p(H;T).
\]
The limit exists because $p(H;T)$ is the average of $p(H;T-v)$ over the vertices $v$ of $T$, so the maximum is non-increasing in $n$. This is the tournament analogue of the inducibility of graphs, which was introduced by Pippenger and Golumbic \cite{PG}.

The exact value of $I(H)$ is known for only a few tournaments $H$. The cyclic triangle has inducibility $1/4$ \cite{KBS}. Burke, Lidick\'y, Pfender and Phillips \cite{BLPP} determined the inducibility of every tournament on at most four vertices, and Coregliano, Parente and Sato \cite{CPS} determined it for five strongly connected tournaments on five vertices. Two conjectures concern carousels of every order. For even $n\ge4$, the carousel $R_n$ is the tournament obtained from $R_{n+1}$ by deleting a vertex; since $R_{n+1}$ is vertex-transitive, the choice of the vertex does not matter.
\begin{itemize}[leftmargin=2em,itemsep=2pt,topsep=3pt]
\item Coregliano \cite[Conjecture 5.4]{Cor} conjectured that the limit of the carousels maximises the density of $R_{2k+1}$. This density is $4^{-k}$, so the conjecture states that $I(R_{2k+1})=4^{-k}$.
\item Burke, Lidick\'y, Pfender and Phillips \cite[Conjecture 3]{BLPP} conjectured that, for all $n\ge\ell\ge5$, the carousel $R_n$ is the unique $n$-vertex tournament with the maximum number of copies of $R_\ell$.
\end{itemize}

The value $4^{-k}$ has a simple geometric explanation. In the limit, the carousels become the \emph{circle tournament}, in which each point of a circle beats the open semicircle that follows it clockwise. The limiting density of $R_{2k+1}$ is therefore the probability that $2k+1$ random points of the circle induce a copy of $R_{2k+1}$. To sample these points, we may first choose $2k+1$ random diameters and then choose one endpoint of each diameter by a fair coin toss. We claim that, for any $2k+1$ distinct diameters, exactly two of the $2^{2k+1}$ choices of endpoints induce $R_{2k+1}$, namely the two choices in which chosen and unchosen endpoints alternate around the circle. The probability is then $2/2^{2k+1}=4^{-k}$.

To prove the claim, suppose first that the chosen points induce $R_{2k+1}$. Then each of them beats exactly $k$ others. If two consecutive endpoints $x,y$, in clockwise order, were both chosen, then $x$ would beat $y$ and also every chosen point that $y$ beats, since the antipode of $x$ is not chosen. This is impossible. Two consecutive endpoints cannot both be unchosen either, because their antipodes would be consecutive and both chosen. So the choices alternate. Conversely, if they alternate, then each chosen point beats the next $k$ chosen points clockwise, exactly as in $R_{2k+1}$. In Section~\ref{sec:regular} we also derive the value $4^{-k}$ from an exact count in $R_n$.

Every copy of $R_{2k+1}$ is a regular set, and hence a parity-regular set. Dividing the bound in Theorem~\ref{thm:fixed} by $\binom n{2k+1}$ and letting $n\to\infty$ therefore gives the following estimate.

\begin{corollary}\label{cor:odd}
For every $k\ge1$,
\[
4^{-k}\ \le\ I(R_{2k+1})\ \le\ (2k+1)!\Bigl(\frac{e}{4k+2}\Bigr)^{2k+1}\ \le\ e^{1/(24k+12)}\sqrt{\tfrac{\pi(2k+1)}2}\;4^{-k}.
\]
More generally, the same upper bounds hold for the limit, as $n\to\infty$, of the maximum of $\pr_{2k+1}(T)/\binom n{2k+1}$ over the tournaments $T$ on $n$ vertices.
\end{corollary}

Thus the value $4^{-k}$ in Coregliano's conjecture is correct up to a factor $O(\sqrt k)$, even if we count all regular tournaments of order $2k+1$ together, and more generally all parity-regular sets of size $2k+1$. In particular, $I(R_{2k+1})^{1/k}\to1/4$ as $k\to\infty$. This establishes the exponential base of $I(R_{2k+1}).$

For carousels of even order, we show that $k\,4^{1-k}\le I(R_{2k})\le k\,I(R_{2k-1})$ for every $k\ge2$ (Proposition~\ref{prop:even}). In particular, if Coregliano's conjecture holds for $R_{2k-1}$, then $I(R_{2k})=k\,4^{1-k}$.

\subsection{The parity identity}
Theorems~\ref{thm:lucas} and~\ref{thm:fixed} are consequences of one identity, which we now state. For $W\subseteq V$ and $u\in V$, let $d_W(u)$ denote the number of in-neighbours of $u$ in $W$. When $u\in W$, this is the in-degree of $u$ in $T[W]$.

The empty set and all singletons are parity-regular. We record the parities of the in-degrees by the signs
\[
\xi_u(W)=(-1)^{d_W(u)}\in\{1,-1\}\qquad(W\subseteq V,\ u\in V).
\]
Thus $X$ is parity-regular exactly when the sign $\xi_u(X)$ is the same for all $u\in X$.

Let $t_u$ $(u\in V)$ be real weights, and write $t^X=\prod_{u\in X}t_u$ for $X\subseteq V$. We define the generating functions of the parity-regular sets of odd size and of even size by
\begin{equation}\label{eq:F}
\Fo=\sum_{\substack{X\subseteq V\text{ parity-regular}\\|X|\ \mathrm{odd}}}t^X
\qquad\text{and}\qquad
\Fe=\sum_{\substack{X\subseteq V\text{ parity-regular}\\|X|\ \mathrm{even}}}t^X.
\end{equation}
Both depend on $T$ and on the weights $t_u$. The empty set contributes $1$ to $\Fe$. For $t\ge0$ let
\[
\lambda(t)=\frac t2+\sqrt{1+\frac{t^2}4},
\]
so that $\lambda(1)=\varphi$. We write $\Re(z)$ for the real part of a complex number $z$.

\begin{theorem}\label{thm:identity}
Let $T$ be a tournament on $V$, and let $t_u$ $(u\in V)$ be real numbers. Then
\begin{align}
\Fo&=\sum_{\substack{W\subseteq V\\|W|\ \mathrm{odd}}}2^{1-|W|}\,t^W\,\Re\Bigl[\,\prod_{u\in V\setminus W}\bigl(1+\tfrac{i\,t_u}2\,\xi_u(W)\bigr)\Bigr],\label{eq:odd}\\
1+\Fe&=\sum_{\substack{W\subseteq V\\|W|\ \mathrm{even}}}2^{1-|W|}\,t^W\,\Re\Bigl[\,\prod_{u\in V\setminus W}\bigl(1+\tfrac{i\,t_u}2\,\xi_u(W)\bigr)\Bigr].\label{eq:even}
\end{align}
Consequently, if $t_u\ge0$ for all $u\in V$, then
\begin{equation}\label{eq:bounds}
\Fo\le\prod_{u\in V}\lambda(t_u)-\prod_{u\in V}\lambda(t_u)^{-1}
\qquad\text{and}\qquad
1+\Fe\le\prod_{u\in V}\lambda(t_u)+\prod_{u\in V}\lambda(t_u)^{-1}.
\end{equation}
\end{theorem}

The left-hand sides depend on the arcs inside each set in a complicated way. On the right-hand sides, the tournament enters only through the signs $\xi_u(W)$. Every factor $1\pm i\,t_u/2$ has modulus $\sqrt{1+t_u^2/4}$, whatever the sign is, so bounding each real part by the modulus removes the dependence on $T$. The imaginary unit comes from antisymmetry: a set $S$ of even size contains exactly $\binom{|S|}2$ arcs, and $(-1)^{\binom{|S|}2}=i^{|S|}$. In a graph, by contrast, each edge inside $S$ contributes to the degrees of both its endpoints, so these contributions cancel modulo $2$ and no imaginary unit appears. The same computation then produces the real factors $1\pm t_u/2$, and it gives nothing better than the trivial bound $\prod_u(1+t_u)$.

Taking all weights equal to $1$ and adding the two bounds in~\eqref{eq:bounds}, we see that $T$ has at most $2\varphi^n-1$ parity-regular sets. The base $\varphi$ is optimal (Corollary~\ref{cor:phi}).

\subsection{Related work}
Parity conditions on degrees have a long history in graph theory. Gallai proved that the vertex set of every graph can be partitioned into two sets, each inducing a subgraph in which all degrees are even (see \cite[Problem 5.17]{Lov}). Ferber and Krivelevich \cite{FK} proved that every graph without isolated vertices has an induced subgraph of linear size in which all degrees are odd, which settled an old conjecture studied by Caro \cite{Caro} and Scott \cite{Scott}, among others. These results guarantee large sets with a parity property, whereas we bound the number of such sets from above.

Carousels are also extremal for directed cycles. Grzesik, Kr\'al', Lov\'asz and Volec \cite{GKLV} showed that the random tournament asymptotically maximises the number of directed cycles of length $\ell$ exactly when $\ell$ is not divisible by $4$. For $\ell$ divisible by $4$, Fang and Huang \cite{FH} showed that the carousels asymptotically maximise this number.

\subsection{Organisation}
Section~\ref{sec:identity} proves the identity. Section~\ref{sec:regular} proves Theorems~\ref{thm:lucas} and~\ref{thm:fixed} and Corollary~\ref{cor:odd}, and it treats carousels of even order. Section~\ref{sec:final} contains open questions and further remarks.

\section{Proof of the parity identity}\label{sec:identity}

The proof rests on three short lemmas. Only the second of them uses that $T$ is a tournament.

\begin{lemma}\label{lem:test}
Let $X$ be a finite set, and let $\tau_u\in\{1,-1\}$ for $u\in X$. Then
\[
2^{1-|X|}\sum_{\substack{S\subseteq X\\|S|\ \mathrm{even}}}\ \prod_{u\in S}\tau_u=
\begin{cases}
\mathbf 1[\tau_u\text{ is constant on }X]&\text{if }X\ne\emptyset,\\
2&\text{if }X=\emptyset.
\end{cases}
\]
\end{lemma}

\begin{proof}
Expand the two products $\prod_{u\in X}(1+\tau_u)$ and $\prod_{u\in X}(1-\tau_u)$. In their sum, the terms with $|S|$ odd cancel and the terms with $|S|$ even appear twice. Hence the left-hand side equals
\[
2^{-|X|}\Bigl(\prod_{u\in X}(1+\tau_u)+\prod_{u\in X}(1-\tau_u)\Bigr).
\]
Suppose that $X\ne\emptyset$. The first product equals $2^{|X|}$ if all $\tau_u=1$, and $0$ otherwise. The second product equals $2^{|X|}$ if all $\tau_u=-1$, and $0$ otherwise. This gives the first case. If $X=\emptyset$, both products are empty and equal $1$, so the left-hand side equals $2$.
\end{proof}

\begin{lemma}\label{lem:anti}
Let $W,S\subseteq V$ be disjoint, and let $|S|$ be even. Then
\[
\prod_{u\in S}\xi_u(W\cup S)=\prod_{u\in S}i\,\xi_u(W).
\]
\end{lemma}

\begin{proof}
Let $u\in S$. Every in-neighbour of $u$ in $W\cup S$ lies either in $W$ or in $S$, so
\[
d_{W\cup S}(u)=d_W(u)+d_S(u).
\]
Hence the left-hand side equals $(-1)^e\prod_{u\in S}\xi_u(W)$, where $e=\sum_{u\in S}d_S(u)$. Every arc inside $S$ has exactly one head, so $e$ is the number of arcs inside $S$. Since $T$ is a tournament, $e=\binom{|S|}2$. Write $|S|=2j$. Then $\binom{2j}2=j(2j-1)$ has the same parity as $j$, so $(-1)^e=(-1)^j=i^{|S|}$.
\end{proof}

\begin{lemma}\label{lem:real}
Let $U$ be a finite set, and let $z_u$ $(u\in U)$ be purely imaginary complex numbers. Then
\[
\sum_{\substack{S\subseteq U\\|S|\ \mathrm{even}}}\ \prod_{u\in S}z_u=\Re\Bigl[\,\prod_{u\in U}(1+z_u)\Bigr].
\]
\end{lemma}

\begin{proof}
Expanding the product on the right gives the sum of $\prod_{u\in S}z_u$ over all $S\subseteq U$. The term for $S$ is real if $|S|$ is even and purely imaginary if $|S|$ is odd. Taking the real part therefore leaves exactly the terms with $|S|$ even.
\end{proof}

\begin{proof}[Proof of the identities~\eqref{eq:odd} and~\eqref{eq:even}]
We first prove~\eqref{eq:odd} by a chain of equalities, and we justify each step below the chain.
\begin{align}
\Fo&=\sum_{\substack{X\subseteq V\\|X|\ \mathrm{odd}}}t^X\,\mathbf 1\bigl[\xi_u(X)\text{ is constant on }X\bigr]\label{eq:s1}\\
&=\sum_{\substack{X\subseteq V\\|X|\ \mathrm{odd}}}2^{1-|X|}\,t^X\sum_{\substack{S\subseteq X\\|S|\ \mathrm{even}}}\ \prod_{u\in S}\xi_u(X)\label{eq:s2}\\
&=\sum_{\substack{X\subseteq V\\|X|\ \mathrm{odd}}}2^{1-|X|}\,t^X\sum_{\substack{S\subseteq X\\|S|\ \mathrm{even}}}\ \prod_{u\in S}i\,\xi_u(X\setminus S)\label{eq:s3}\\
&=\sum_{\substack{W\subseteq V\\|W|\ \mathrm{odd}}}2^{1-|W|}\,t^W\sum_{\substack{S\subseteq V\setminus W\\|S|\ \mathrm{even}}}\ \prod_{u\in S}\tfrac{i\,t_u}2\,\xi_u(W)\label{eq:s4}\\
&=\sum_{\substack{W\subseteq V\\|W|\ \mathrm{odd}}}2^{1-|W|}\,t^W\,\Re\Bigl[\,\prod_{u\in V\setminus W}\bigl(1+\tfrac{i\,t_u}2\,\xi_u(W)\bigr)\Bigr].\label{eq:s5}
\end{align}
\begin{itemize}[leftmargin=2.6em,labelwidth=1.9em,itemsep=2pt,topsep=3pt]
\item[\eqref{eq:s1}] This is the definition of $\Fo$ in~\eqref{eq:F}, because $X$ is parity-regular exactly when $\xi_u(X)$ is constant on $X$.
\item[\eqref{eq:s2}] We apply Lemma~\ref{lem:test} to each $X$, with $\tau_u=\xi_u(X)$.
\item[\eqref{eq:s3}] We apply Lemma~\ref{lem:anti} with $W=X\setminus S$, so that $X=W\cup S$.
\item[\eqref{eq:s4}] We substitute $W=X\setminus S$. The map $(X,S)\mapsto(W,S)$ is a bijection from the pairs with $S\subseteq X$ to the pairs of disjoint sets. Since $|S|$ is even, $|W|$ is odd exactly when $|X|$ is odd. Finally, $2^{-|X|}\,t^X=2^{-|W|}\,t^W\prod_{u\in S}\frac{t_u}2$, and we move the factors $\frac{t_u}2$ into the product over $S$.
\item[\eqref{eq:s5}] We apply Lemma~\ref{lem:real} with $U=V\setminus W$ and $z_u=\frac{i\,t_u}2\,\xi_u(W)$. These numbers are purely imaginary because $t_u$ and $\xi_u(W)$ are real.
\end{itemize}
This proves~\eqref{eq:odd}. For~\eqref{eq:even}, we use the same chain with $|X|$ and $|W|$ even instead of odd. The only difference is the term $X=\emptyset$. It contributes $1$ to $\Fe$, but by Lemma~\ref{lem:test} it contributes $2$ to the sum in~\eqref{eq:s2}. So the chain now starts with $1+\Fe$.
\end{proof}

\begin{proof}[Proof of the bounds~\eqref{eq:bounds}]
Assume that $t_u\ge0$ for all $u\in V$. Each factor $1+\frac{i\,t_u}2\,\xi_u(W)$ in~\eqref{eq:odd} has modulus $\sqrt{1+t_u^2/4}$, and $\Re(z)\le|z|$ for every complex number $z$. Hence
\begin{align*}
\Fo\ &\le\ \sum_{\substack{W\subseteq V\\|W|\ \mathrm{odd}}}2^{1-|W|}\,t^W\prod_{u\in V\setminus W}\sqrt{1+\tfrac{t_u^2}4}\\
&=\ \prod_{u\in V}\Bigl(\sqrt{1+\tfrac{t_u^2}4}+\tfrac{t_u}2\Bigr)-\prod_{u\in V}\Bigl(\sqrt{1+\tfrac{t_u^2}4}-\tfrac{t_u}2\Bigr).
\end{align*}
To see the equality, expand the two products in the second line. In their difference, the terms with $|W|$ even cancel and the terms with $|W|$ odd appear twice.

The factors of the first product are the numbers $\lambda(t_u)$. The factors of the second product are their inverses, because
\begin{equation}\label{eq:inverse}
\Bigl(\sqrt{1+\tfrac{t^2}4}+\tfrac t2\Bigr)\Bigl(\sqrt{1+\tfrac{t^2}4}-\tfrac t2\Bigr)=1\qquad(t\ge0).
\end{equation}
This proves the first bound in~\eqref{eq:bounds}. The second bound follows in the same way from~\eqref{eq:even}. There $|W|$ is even, so the two products are added instead of subtracted.
\end{proof}

\begin{remark}\label{rem:signs}
The identity extends to tournaments whose vertices carry signs. Fix signs $\sigma_u\in\{1,-1\}$ for $u\in V$. Call a set $X\subseteq V$ \emph{$\sigma$-parity-regular} if $\sigma_u\,\xi_u(X)$ is the same for all $u\in X$. Theorem~\ref{thm:identity} remains true for $\sigma$-parity-regular sets if every $\xi_u(W)$ is replaced by $\sigma_u\,\xi_u(W)$. Indeed, both sides of the identity in Lemma~\ref{lem:anti} are multiplied by $\prod_{u\in S}\sigma_u$, and the rest of the proof does not change. The bounds~\eqref{eq:bounds} therefore hold as well, and there are at most $2\varphi^n-1$ such sets.

This bound is nearly sharp. Let $F_j$ denote the $j$-th Fibonacci number, with $F_1=F_2=1$. A transitive tournament whose signs alternate along its order has exactly $F_{n+3}-1\approx1.894\,\varphi^n$ $\sigma$-parity-regular sets \cite[Proposition 3.5]{SK}.
\end{remark}

\section{Regular subtournaments}\label{sec:regular}

Taking all weights equal to $t\ge0$ in the first bound of~\eqref{eq:bounds}, we obtain, for every tournament $T$ on $n$ vertices,
\begin{equation}\label{eq:reg}
\sum_{m\ \mathrm{odd}}\pr_m(T)\,t^m\ \le\ \lambda(t)^n-\lambda(t)^{-n}.
\end{equation}
Since $\reg_m(T)\le\pr_m(T)$ for every odd $m$, the same bound holds for regular sets.

\subsection{Regular sets in carousels}
Let $n=2k+1\ge3$. Since $\gcd(k,n)=1$, the pairs $\{a,a+k\}$ with $a\in\Z_n$ are the edges of a Hamiltonian cycle on $\Z_n$, which we denote by $C$. Its vertices in cyclic order are $0,k,2k,\dots$. For a matching $M$ of $C$, possibly empty, let $X_M\subseteq\Z_n$ denote the set of vertices that are not covered by $M$. Figure~\ref{fig:matching} shows an example with $X_M=\{0,2,5\}$.

\begin{lemma}\label{lem:matching}
Let $n=2k+1\ge3$, and let $M$ be a matching of $C$ with $r$ edges.
\begin{enumerate}
\item The tournament $R_n[X_M]$ is isomorphic to $R_{n-2r}$. In particular, $X_M$ is a regular set.
\item The matching $M$ is determined by the set $X_M$.
\end{enumerate}
\end{lemma}

\begin{proof}
(a) Let $x\in X_M$. In $R_n$, the in-neighbours of $x$ are $x-1,\dots,x-k$ and its out-neighbours are $x+1,\dots,x+k$. Let $\{a,a+k\}$ be an edge of $M$. If $a=x-i$ with $1\le i\le k$, then $a+k=x+(k-i)$. This vertex is not $x$, because $x$ is uncovered, so it is an out-neighbour of $x$. If $a=x+i$ with $1\le i\le k$, then $a+k=x-(k+1-i)$, which is an in-neighbour of $x$. So each edge of $M$ contains exactly one in-neighbour and one out-neighbour of $x$. Hence $x$ has in-degree and out-degree $k-r$ in $R_n[X_M]$.

The out-neighbours of $x$ in $X_M$ are the elements of $X_M$ among $x+1,\dots,x+k$. They are therefore the first $k-r$ elements of $X_M$ that follow $x$ in the cyclic order of $\Z_n$. Since $|X_M|=2(k-r)+1$, numbering $X_M$ in cyclic order gives an isomorphism from $R_n[X_M]$ to $R_{2(k-r)+1}$.

(b) Let $U$ be the set of vertices covered by $M$. Since $n$ is odd, $U\ne\Z_n$, so $C[U]$ is a disjoint union of paths. A path has at most one perfect matching. Hence $M$, which is a perfect matching of $C[U]$, is determined by $U$.
\end{proof}

\begin{lemma}\label{lem:count}
Let $n\ge3$ be odd. Then $\sum_Mt^{|X_M|}=\lambda(t)^n-\lambda(t)^{-n}$ for every $t>0$, where $M$ runs over all matchings of $C$, including the empty one.
\end{lemma}

\begin{proof}
We first count matchings of paths. For $j\ge0$, let $P_j$ be the path with $j$ vertices, and let
\[
p_j=\sum_{M}t^{u(M)},
\]
where $M$ runs over all matchings of $P_j$, and $u(M)=j-2|M|$ is the number of vertices of $P_j$ that $M$ leaves uncovered. Then $p_0=1$ and $p_1=t$. We claim that
\begin{equation}\label{eq:path}
p_j=t\,p_{j-1}+p_{j-2}\qquad(j\ge2).
\end{equation}
Let $v$ be an end vertex of $P_j$. If a matching leaves $v$ uncovered, then its edges form a matching of the path $P_j-v$ on $j-1$ vertices, and $v$ contributes a factor $t$. These matchings contribute $t\,p_{j-1}$ to $p_j$. Every other matching contains the edge $vw$, where $w$ is the only neighbour of $v$. Its remaining edges form a matching of the path $P_j-v-w$ on $j-2$ vertices with the same uncovered vertices. These matchings contribute $p_{j-2}$.

We now turn to the cycle $C$. Fix an edge $e$ of $C$. The matchings of $C$ that do not contain $e$ are the matchings of the path $C-e$ on $n$ vertices. The matchings that contain $e$ correspond, after removing $e$ and its two endpoints, to the matchings of a path on $n-2$ vertices, and the uncovered vertices stay the same. Hence the sum $\sum_{M}t^{|X_M|}$ in the lemma equals $p_n+p_{n-2}$.

It remains to evaluate $p_n+p_{n-2}$. Put $\lambda=\lambda(t)$ and $\tilde\lambda=-\lambda^{-1}$. By~\eqref{eq:inverse}, $\tilde\lambda=\frac t2-\sqrt{1+t^2/4}$. So $\lambda+\tilde\lambda=t$ and $\lambda\tilde\lambda=-1$, which means that $\lambda$ and $\tilde\lambda$ are the roots of $z^2=tz+1$. We show by induction that
\[
p_j+p_{j-2}=\lambda^j+\tilde\lambda^j\qquad(j\ge2).
\]
For $j=2$ and $j=3$, both sides equal $t^2+2$ and $t^3+3t$, respectively. For $j\ge4$, both sides satisfy the recurrence $x_j=t\,x_{j-1}+x_{j-2}$: the left-hand side by~\eqref{eq:path}, and the right-hand side because $\lambda^2=t\lambda+1$ and $\tilde\lambda^2=t\tilde\lambda+1$. Taking $j=n$, we obtain $p_n+p_{n-2}=\lambda^n+\tilde\lambda^n$. Since $n$ is odd, this equals $\lambda^n-\lambda^{-n}$.
\end{proof}

\begin{proof}[Proof of the bounds in Theorem~\ref{thm:lucas}]
The cases $n=1$ and $t=0$ are trivial, so let $n\ge3$ be odd and let $t>0$. By Lemma~\ref{lem:matching}, the sets $X_M$ are distinct regular sets of $R_n$. Together with Lemma~\ref{lem:count} and the bound~\eqref{eq:reg} for $R_n$, this yields
\[
\lambda(t)^n-\lambda(t)^{-n}=\sum_Mt^{|X_M|}\ \le\ \sum_{m\ge1}\reg_m(R_n)\,t^m\ \le\ \sum_{m\ \mathrm{odd}}\pr_m(R_n)\,t^m\ \le\ \lambda(t)^n-\lambda(t)^{-n}.
\]
So equality holds throughout. In particular, all parity-regular sets of odd size in $R_n$ are regular, and the bound~\eqref{eq:reg} for an arbitrary tournament $T$ is the claimed inequality for parity-regular sets. The inequality for regular sets follows, because $\reg_m(T)\le\pr_m(T)$ for every odd $m$. For $t=1$ the right-hand side of~\eqref{eq:reg} is $\varphi^n-\varphi^{-n}=\varphi^n+(-\varphi)^{-n}$, which equals $L_n$ by Binet's formula.
\end{proof}

The equality in this proof shows that the sets $X_M$ are all the parity-regular sets of odd size in $R_n$, and hence all its regular sets. An $n$-cycle has $\frac n{n-r}\binom{n-r}r$ matchings with $r$ edges. Hence, for odd $m\le n$,
\begin{equation}\label{eq:regRn}
\reg_m(R_n)=\frac n{n-r}\binom{n-r}r,\qquad r=\frac{n-m}2,
\end{equation}
and by Lemma~\ref{lem:matching}(a) all these sets induce copies of $R_m$.

It remains to show that no other tournament has $L_n$ parity-regular sets of odd size. This also covers regular sets, because a tournament with $L_n$ regular sets has at least $L_n$ parity-regular sets of odd size, and hence exactly $L_n$. For this we examine when equality holds in the parity bounds~\eqref{eq:bounds}. Recall that a tournament is \emph{transitive} if it contains no cyclic triangle.

\begin{proof}[Proof of uniqueness in Theorem~\ref{thm:lucas}]
Let $n$ be odd, and let $T$ be a tournament on $n$ vertices with exactly $L_n$ parity-regular sets of odd size. The case $n=1$ is trivial. If $n=3$, then $L_3=4$, so $V$ itself is parity-regular. The three in-degrees of $T$ have the same parity and sum to $3$, so they are all equal to $1$, and $T$ is the cyclic triangle $R_3$. Let $n\ge5$.

Take all weights equal to $1$. Then $\Fo=L_n=\varphi^n-\varphi^{-n}$, so the first bound in~\eqref{eq:bounds} holds with equality. We obtained this bound from~\eqref{eq:odd} by replacing the real part of each product by its modulus. All coefficients $2^{1-|W|}$ in~\eqref{eq:odd} are positive. So for every set $W\subseteq V$ of odd size, the product
\[
\prod_{u\in V\setminus W}\bigl(1+\tfrac i2\,\xi_u(W)\bigr)
\]
equals its modulus, and in particular it is real.

We claim that, for every $W\subseteq V$ of odd size, exactly half of the signs $\xi_u(W)$ with $u\in V\setminus W$ are equal to $1$. Let $p$ and $q$ be the numbers of these signs that are equal to $1$ and to $-1$, respectively. Taking complex conjugates if necessary, we may assume that $p\ge q$. Multiplying the product by $2^{p+q}$, we see that $(2+i)^p(2-i)^q=5^q(2+i)^{p-q}$ is real. Hence $(2+i)^{p-q}=(2-i)^{p-q}$. Since $2+i$ and $2-i$ are non-associate Gaussian primes, unique factorisation gives $p=q$. This proves the claim.

We apply the claim to two kinds of sets $W$. First, let $W=\{w\}$ for a vertex $w$. Then $\xi_u(W)=-1$ exactly when $w\to u$. By the claim, $w$ beats exactly half of the other vertices. Since $w$ was arbitrary, $T$ is regular, and every in-degree of $T$ equals $k=(n-1)/2$.

Next, let $S$ be a set of four vertices, and let $W=V\setminus S$. The size of $W$ is $n-4$, which is odd. For $u\in S$ we have $d_W(u)=k-d_S(u)$. By the claim, exactly two of the four numbers $d_W(u)$ with $u\in S$ are even. Hence two of the four in-degrees of $T[S]$ are even and two are odd. Suppose that $S$ consists of a cyclic triangle and a vertex $v$. If $v$ beats the whole triangle, then the in-degrees of $T[S]$ are $2,2,2,0$. If $v$ is beaten by the whole triangle, they are $1,1,1,3$. In both cases all four in-degrees have the same parity, which is impossible. So the in-neighbourhood and the out-neighbourhood of every vertex of $T$ contain no cyclic triangle, that is, they induce transitive tournaments. The carousel $R_n$ is the only regular tournament on $n$ vertices with this property; see \cite[Corollary 1.4]{Cor}.
\end{proof}

We now count the parity-regular sets of all sizes, odd and even.

\begin{corollary}\label{cor:phi}
Every tournament on $n$ vertices has at most $2\varphi^n-1$ parity-regular sets, the empty set included. The base $\varphi$ is optimal: for odd $n$, the carousel $R_n$ has more than $\varphi^n$ parity-regular sets.
\end{corollary}

\begin{proof}
Take all weights equal to $1$ and add the two bounds in~\eqref{eq:bounds}. This gives $1+\Fo+\Fe\le2\varphi^n$. For the second statement, note that the $L_n$ regular sets of $R_n$ and the empty set are parity-regular, and that $L_n+1=\varphi^n-\varphi^{-n}+1>\varphi^n$.
\end{proof}

For comparison, the expected number of parity-regular sets in a uniformly random tournament $T$ on $n$ vertices is only $(2+o(1))(3/2)^n$. To see this, let $X\subseteq V$ be a set of size $m\ge1$. The parities of the $m$ in-degrees of $T[X]$ are uniformly distributed, subject to the condition that their sum is congruent to $\binom m2$ modulo $2$. Indeed, reversing the arc between two vertices changes the parities of exactly these two in-degrees. Any two parity patterns that satisfy the condition differ at an even number of vertices. Pairing up these vertices and reversing the arc inside each pair gives a bijection between the tournaments on $X$ with the first pattern and those with the second. So the parities are all equal with probability $2^{1-m}$ if $m$ is odd, with probability $2^{2-m}$ if $m$ is divisible by $4$, and with probability $0$ if $m\equiv2\pmod4$. Summing over all $X$ gives the claim. Regular sets are much rarer still: by McKay's asymptotic formula for the number of labelled regular tournaments \cite{McK}, their expected number is $e^{\Theta(n^{2/3})}$.

\subsection{Regular sets of a fixed size}

\begin{proof}[Proof of Theorem~\ref{thm:fixed}]
Put $m=2k+1$, and let $t>0$. Since $\lambda(t)=e^{\operatorname{arsinh}(t/2)}$ and $\operatorname{arsinh}x\le x$ for $x\ge0$, we have $\lambda(t)\le e^{t/2}$. Keeping only one term on the left-hand side of~\eqref{eq:reg}, we find that $\pr_m(T)\le t^{-m}\lambda(t)^n\le t^{-m}e^{nt/2}$. The choice $t=2m/n$ gives $\pr_m(T)\le(en/2m)^m$. The bound for regular sets follows, because $\reg_m(T)\le\pr_m(T)$.
\end{proof}

\begin{proof}[Proof of Corollary~\ref{cor:odd}]
Put $m=2k+1$. By Theorem~\ref{thm:fixed}, and since $\binom nm\sim n^m/m!$ as $n\to\infty$, the maximum of $\pr_m(T)/\binom nm$ over the tournaments on $n$ vertices is at most $m!\,(e/2m)^m+o(1)$. This maximum is non-increasing in $n$, for the same reason as in the definition of $I(H)$, so its limit exists. Robbins' form of Stirling's formula \cite{Rob} states that
\begin{equation}\label{eq:robbins}
m!\le\sqrt{2\pi m}\,(m/e)^m\,e^{1/(12m)}.
\end{equation}
Hence $m!\,(e/2m)^m\le e^{1/(12m)}\sqrt{2\pi m}\;2^{-m}$, which is the last expression in the corollary. Since every copy of $R_m$ is a parity-regular set, these bounds hold for $I(R_m)$.

For the lower bound, let $n\to\infty$ through the odd integers. By~\eqref{eq:regRn} and the remark after it, $R_n$ contains
\[
\frac{2n}{n+m}\binom{(n+m)/2}m=(1+o(1))\,\frac{2\,(n/2)^m}{m!}=(1+o(1))\,2^{1-m}\binom nm
\]
copies of $R_m$. So $p(R_m;R_n)\to2^{1-m}=4^{-k}$, and therefore $I(R_m)\ge4^{-k}$.
\end{proof}

\subsection{Carousels of even order}
The following proposition bounds the inducibility of $R_{2k}$ in terms of that of $R_{2k-1}$.

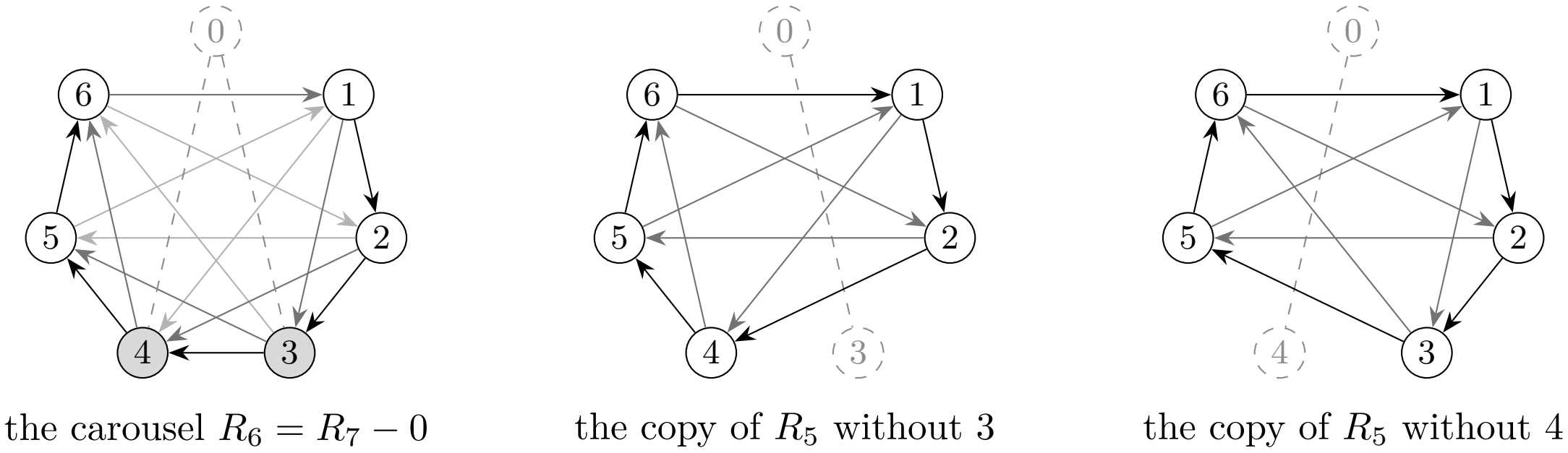
\begin{figure}[t]
\centering
\begin{tikzpicture}[>={Stealth[length=1.9mm]},v/.style={circle,draw,inner sep=1.3pt,minimum size=4.6mm,font=\footnotesize,fill=white},gone/.style={v,dashed,draw=black!45,text=black!45}]
\begin{scope}
\node[gone] (a0) at (90:1.55) {0};
\foreach \i in {1,2,5,6}{\node[v] (a\i) at ({90-360/7*\i}:1.55) {\i};}
\foreach \i in {3,4}{\node[v,fill=black!15] (a\i) at ({90-360/7*\i}:1.55) {\i};}
\foreach \i/\j in {1/4,2/5,3/6,5/1,6/2}{\draw[->,black!30] (a\i)--(a\j);}
\foreach \i/\j in {1/3,2/4,3/5,4/6,6/1}{\draw[->,black!55] (a\i)--(a\j);}
\foreach \i/\j in {1/2,2/3,3/4,4/5,5/6}{\draw[->,black] (a\i)--(a\j);}
\draw[dashed,black!45] (a0)--(a3); \draw[dashed,black!45] (a0)--(a4);
\node at (0,-2.1) {\small the carousel $R_6=R_7-0$};
\end{scope}
\begin{scope}[xshift=5.2cm]
\foreach \i in {0,3}{\node[gone] (b\i) at ({90-360/7*\i}:1.55) {\i};}
\foreach \i in {1,2,4,5,6}{\node[v] (b\i) at ({90-360/7*\i}:1.55) {\i};}
\draw[dashed,black!45] (b0)--(b3);
\foreach \i/\j in {1/4,2/5,4/6,5/1,6/2}{\draw[->,black!55] (b\i)--(b\j);}
\foreach \i/\j in {1/2,2/4,4/5,5/6,6/1}{\draw[->,black] (b\i)--(b\j);}
\node at (0,-2.1) {\small the copy of $R_5$ without $3$};
\end{scope}
\begin{scope}[xshift=10.4cm]
\foreach \i in {0,4}{\node[gone] (c\i) at ({90-360/7*\i}:1.55) {\i};}
\foreach \i in {1,2,3,5,6}{\node[v] (c\i) at ({90-360/7*\i}:1.55) {\i};}
\draw[dashed,black!45] (c0)--(c4);
\foreach \i/\j in {1/3,2/5,3/6,5/1,6/2}{\draw[->,black!55] (c\i)--(c\j);}
\foreach \i/\j in {1/2,2/3,3/5,5/6,6/1}{\draw[->,black] (c\i)--(c\j);}
\node at (0,-2.1) {\small the copy of $R_5$ without $4$};
\end{scope}
\end{tikzpicture}
\caption{Left: the carousel $R_6$, obtained from $R_7$ by deleting the vertex $0$. The dashed lines are the two edges $\{0,3\}$ and $\{0,4\}$ of the Hamiltonian cycle $C$ that contain $0$. Middle and right: deleting $3$ or $4$ gives the two copies of $R_5$ in $R_6$.}
\label{fig:even}
\end{figure}

\begin{proposition}\label{prop:even}
Let $k\ge2$ and $n\ge2k$. Every tournament $T$ on $n$ vertices satisfies $p(R_{2k};T)\le k\,p(R_{2k-1};T)$, with equality for $T=R_n$. Consequently,
\[
k\,4^{1-k}\ \le\ I(R_{2k})\ \le\ k\,I(R_{2k-1}).
\]
\end{proposition}

\begin{proof}
We first show that $R_{2k}$ contains exactly two copies of $R_{2k-1}$ (Figure~\ref{fig:even}). Fix a vertex $v$ of $R_{2k+1}$, and write $R_{2k}=R_{2k+1}-v$. Let $C$ be the Hamiltonian cycle on $\Z_{2k+1}$ with edges $\{a,a+k\}$. A set of $2k-1$ vertices induces a copy of $R_{2k-1}$ in $R_{2k+1}$ if and only if it is a set $X_M$ for a matching $M$ consisting of one edge, that is, the complement of an edge of $C$. Such a set avoids $v$ if and only if this edge contains $v$. The only edges of $C$ that contain $v$ are $\{v,v+k\}$ and $\{v,v-k\}$. So the two copies of $R_{2k-1}$ in $R_{2k}$ are obtained by deleting $v+k$ and by deleting $v-k$.

For a tournament $H$, let $N(H;T)$ denote the number of vertex sets that induce a copy of $H$ in $T$. We count the pairs $(Y,u)$ such that $Y\subseteq V$ induces a copy of $R_{2k-1}$ in $T$, $u\in V\setminus Y$, and $Y\cup\{u\}$ induces a copy of $R_{2k}$. Every copy of $R_{2k}$ comes from exactly two pairs, and every $Y$ belongs to at most $n-2k+1$ pairs. Hence
\[
2\,N(R_{2k};T)\ \le\ (n-2k+1)\,N(R_{2k-1};T).
\]
Since $\binom n{2k}=\frac{n-2k+1}{2k}\binom n{2k-1}$, it follows that
\[
p(R_{2k};T)=\frac{N(R_{2k};T)}{\binom n{2k}}\ \le\ \frac{n-2k+1}2\cdot\frac{N(R_{2k-1};T)}{\binom n{2k}}=k\cdot\frac{N(R_{2k-1};T)}{\binom n{2k-1}}=k\,p(R_{2k-1};T).
\]

Equality holds if every $Y$ belongs to exactly $n-2k+1$ pairs. So for $T=R_n$ we have to show that every $u\notin Y$ forms a pair with $Y$. Suppose first that $n$ is odd. Then $Y=X_M$ for a matching $M$ of the Hamiltonian cycle on $\Z_n$, and $M$ contains an edge $\{u,w\}$. Removing this edge from $M$ gives a matching $M'$ with $X_{M'}=Y\cup\{u,w\}$. By Lemma~\ref{lem:matching}(a), this set induces a copy of $R_{2k+1}$. Deleting $w$ gives a copy of $R_{2k}$ on $Y\cup\{u\}$. If $n$ is even, then $R_n$ is an induced subtournament of $R_{n+1}$, and the claim follows from the odd case.

Taking the maximum over $T$ and letting $n\to\infty$ gives $I(R_{2k})\le k\,I(R_{2k-1})$. The lower bound follows from $p(R_{2k};R_n)=k\,p(R_{2k-1};R_n)$, because $p(R_{2k-1};R_n)\to4^{1-k}$ as $n\to\infty$ through the odd integers.
\end{proof}

Since $I(R_3)=1/4$ \cite{KBS} and $I(R_5)=1/16$ \cite{CPS}, the proposition gives $I(R_4)=1/2$, which was proved in \cite{BLPP}, and $I(R_6)=3/16$. Moreover, let $k\ge3$, and suppose that $R_n$ is the unique tournament on $n$ vertices with the maximum number of copies of $R_{2k-1}$. By the proposition, the same then holds for $R_{2k}$. So the odd cases of the conjecture of Burke, Lidick\'y, Pfender and Phillips imply the even cases with $\ell\ge6$.

\section{Concluding remarks}\label{sec:final}

\subsection{Regular sets of a fixed size}
Theorem~\ref{thm:lucas} compares the regular sets of a tournament with those of the carousel through their generating functions. Does the comparison hold coefficient by coefficient?

\begin{question}\label{q:coefficients}
Let $T$ be a tournament on $n$ vertices. Is $\reg_m(T)\le\reg_m(R_n)$ for every $m\ge1$?
\end{question}

A positive answer would remove the factor of order $\sqrt k$ from Corollary~\ref{cor:odd}. It would thus imply Coregliano's conjecture, even for all regular tournaments of order $2k+1$ together. The parity identity is not responsible for this factor, since $R_n$ attains the bound~\eqref{eq:reg} on the generating function for every odd $n$ and every $t\ge0$. The factor is lost only when we extract a single coefficient.

For even $n$, we do not even know the maximum of the total number of regular sets. As in Remark~\ref{rem:signs}, let $F_n$ denote the $n$-th Fibonacci number. For even $n\ge4$, the carousel $R_n$ has $2F_n$ regular sets \cite[Corollary 4.6]{SK}, whereas~\eqref{eq:reg} with $t=1$ gives the upper bound $\varphi^n-\varphi^{-n}=\sqrt5\,F_n$. A complete enumeration shows that the answer to Question~\ref{q:coefficients} is positive for $n\le8$.

\subsection{Parity-regular sets}
Let $E(n) = \max_{|V(T)|=n} \sum_{m \geq 0} \pr_m(T) $ denote the maximum number of parity-regular sets in a tournament on $n$ vertices. By Corollary~\ref{cor:phi}, $\varphi^n<E(n)\le2\varphi^n-1$ for every odd $n$.

\begin{question}\label{q:constant}
What is the value of $\displaystyle\limsup_{n\to\infty}\,E(n)/\varphi^n$?
\end{question}

The answer lies between $1$ and $2$. By Theorem~\ref{thm:lucas}, for odd $n$ the carousel $R_n$ has the maximum number of parity-regular sets of odd size. However, $E(n)$ also counts the sets of even size, and the carousels need not be optimal for all sizes together. For example, $R_7$ has $29$ parity-regular sets of odd size, and its only parity-regular set of even size is the empty set. The tournament on $\Z_7$ in which $x\to x+1$, $x\to x+2$ and $x\to x+4$ has only $22$ parity-regular sets of odd size, but it has $15$ of even size. So it has $37$ parity-regular sets in total, whereas $R_7$ has $30$.

For tournaments with signs on the vertices, the corresponding constant lies between $1.894$ and $2$ by Remark~\ref{rem:signs}. Without signs, we do not even know whether it is larger than $1$.

One can also ask about parity-regular sets of a fixed size.

\begin{question}\label{q:fixedparity}
Is there an absolute constant $C$ such that, for every fixed $k\ge1$, every tournament on $n$ vertices has at most $(C\,4^{-k}+o(1))\binom n{2k+1}$ parity-regular sets of size $2k+1$ as $n\to\infty$?
\end{question}

We conjecture a positive answer in the extended version \cite{SK}. Corollary~\ref{cor:odd} gives this bound with a factor of order $\sqrt k$ in place of $C$. A positive answer would therefore determine $I(R_{2k+1})$ up to a constant factor. The constant $C=1$ is not sufficient, so the carousels are not always optimal for parity-regular sets of a fixed odd size. For example, split the vertices into two equal halves $V_1$ and $V_2$, let every vertex of $V_1$ beat every vertex of $V_2$, and orient the arcs inside each half at random. As $n\to\infty$, the expected density of parity-regular sets of size $7$ tends to $\frac{71}{64}\cdot4^{-3}$.

\subsection{The extended version}
The extended version of this paper \cite{SK} develops the method further. It treats vertex signs and $2$-coloured tournaments. It shows that the copies of regular tournaments concentrate on vertices whose in-degree and out-degree are nearly equal, and that the conjectured bound $4^{-k}$ holds on average when the orders $2k+1$ are given Poisson weights. It also proves Coregliano's bound for locally transitive tournaments, and it derives exact formulas for subtournaments on four and five vertices.

\section*{Declaration of AI use}
During the preparation of this work, the authors used Claude from Anthropic
for three purposes: to edit and organize the text, to check the references, and to confirm
computations. The authors have reviewed the output of the tool and take full
responsibility for the content of the paper. All mathematical results and
proofs are due to the authors.

\end{document}